\documentclass{article}

\usepackage[english]{babel}

\usepackage[letterpaper,top=2cm,bottom=2cm,left=3cm,right=3cm,marginparwidth=1.75cm]{geometry}

\usepackage{amsmath}
\usepackage{amssymb}
\usepackage{mathrsfs}
\usepackage{graphicx}
\usepackage[colorlinks=true, allcolors=blue]{hyperref}

\usepackage{amsmath,amssymb,amsthm}

\newtheorem{theorem}{Theorem}
\newtheorem*{fact}{Fact}

\newcommand{\N}{N}
\newcommand{\Z}{Z}
\newcommand{\C}{C}

\title{A Note on Self-Normalizing Sylow Subgroups and $p$-Complements}
\author{N.S. Hekster}
\date{}

\begin{document}
\maketitle

\section*{Introduction}

Let $G$ be a finite group and let $P$ be a Sylow $p$-subgroup of $G$. A classical
theme in finite group theory is the extent to which the local structure of $G$
around $P$ controls the existence of a normal $p$-complement. The present note is
concerned with the case in which $P$ is self-normalizing, that is, $\N_G(P)=P$.

The result presented here originates in Exercise~5C.13 of Isaacs' monograph
\emph{Finite Group Theory}~\cite{Isaacs}, which is attributed there to Gabriel
Navarro. The exercise asserts that if $\N_G(P)=P$, then $\N_G(P')$ has a normal
$p$-complement, where $P'$ denotes the derived subgroup of $P$. To the best of the
author's knowledge, a proof of this statement has not appeared in the literature.
The purpose of this note is to supply a complete proof, relying only on Burnside's
normal $p$-complement theorem, the Schur--Zassenhaus theorem and a Frattini
argument.

In addition, we address the converse. The naive converse is false: the existence of
a normal $p$-complement in $\N_G(P')$ does not by itself force $P$ to be
self-normalizing, since $p'$-elements centralizing $P$ may enlarge $\N_G(P)$. We show
that this is the only obstruction, and thereby obtain a characterization of
self-normalizing Sylow subgroups in terms of $\N_G(P')$ and $\C_G(P)$
(Theorem~\ref{thm:main}).

\section*{Main result}

\begin{theorem}\label{thm:main}
Let $G$ be a finite group, $p$ a prime, $P$ a Sylow $p$-subgroup of $G$, and
$P'=[P,P]$. Then the following are equivalent.
\begin{enumerate}
\item[\textup{(i)}] $\N_G(P)$ is a $p$-group.
\item[\textup{(ii)}] $\N_G(P')$ has a normal $p$-complement and $\C_G(P)$ is a
$p$-group.
\end{enumerate}
\end{theorem}

We use the following standard results.
\begin{fact}[Burnside]
If a Sylow $p$-subgroup $S$ of a finite group $X$ satisfies $S\le \Z(\N_X(S))$,
then $X$ has a normal $p$-complement.
\end{fact}
\begin{fact}[Schur--Zassenhaus]
If $A$ is a normal Hall subgroup of a finite group $X$, then $A$ has a complement
in $X$; if moreover $A$ is solvable, all complements are conjugate in $X$.
\end{fact}

Throughout, set $H=\N_G(P')$. In general, since $P'$ is characteristic in $P$ and $P$ is normal, hence characteristic in $N_G(P)$, $P'$ is characteristic in $N_G(P)$, we get
\[
P\le \N_G(P)\le H, \qquad \N_H(P)=\N_G(P).
\]
In particular $P$ is a Sylow $p$-subgroup of $H$.

\section*{Proof of (i) $\Rightarrow$ (ii)}

Assume (i). Since the Sylow $p$-subgroup $P\subseteq\N_G(P)$, $N_G(P)$ being a $p$-group is equivalent to $\N_G(P)=P$. Then $\C_G(P)\le\N_G(P)=P$, so $\C_G(P)$ is a $p$-group.
It remains to show that $H$ has a normal $p$-complement. Note that
$\N_H(P)=\N_G(P)=P$.

\medskip\noindent\textbf{Step 1: $H/P'$ has a normal $p$-complement.}
Write $\bar H=H/P'$ and $\bar P=P/P'$. Then $\bar P$ is an abelian Sylow $p$-subgroup
of $\bar H$. Since $P'\le P$, the preimage of $\N_{\bar H}(\bar P)$ in $H$ is
$\N_H(P)=P$, so
\[
\N_{\bar H}(\bar P)=\bar P .
\]
As $\bar P$ is abelian, $\bar P\le \Z(\N_{\bar H}(\bar P))$. By Burnside's theorem,
$\bar H$ has a normal $p$-complement $K/P'$.

\medskip\noindent\textbf{Step 2: A complement $Q$ in $K$.}
We have $K\trianglelefteq H$, $H/K$ is a $p$-group, and $|K|=|P'|\cdot m$, where $m$
is the $p'$-part of $|H|$. Thus $P'$ is a normal Sylow $p$-subgroup of $K$. By
Schur--Zassenhaus, $K$ has a complement $Q$ to $P'$. Then $Q$ is a $p'$-group with
$|Q|=m$, so $Q$ is a $p$-complement of $H$. Since $P'$ is solvable, all complements
to $P'$ in $K$ are conjugate in $K$.

\medskip\noindent\textbf{Step 3: Frattini argument.}
For $h\in H$, the conjugate $Q^h\le K$ is again a complement to $P'$ in $K$, so
$Q^h=Q^k$ for some $k\in K$. Hence
\[
H=K\,\N_H(Q)=P'Q\,\N_H(Q)=P'\,\N_H(Q).
\]

\medskip\noindent\textbf{Step 4: A Sylow subgroup of $\N_H(Q)$.}
The group $P'\cap \N_H(Q)$ is a $p$-subgroup of $\N_H(Q)$. Choose a Sylow
$p$-subgroup $S$ of $\N_H(Q)$ containing it: $S\subseteq\N_H(Q)$, so
$P'\cap S\subseteq P'\cap\N_H(Q)\subseteq S$; hence $P'\cap S=P'\cap\N_H(Q)$.
Since $P'\trianglelefteq H$, the set $P'S$ is a $p$-subgroup of $H$, and $H=\N_H(Q)P'=\N_H(Q)P'S$. By Dedekind's Modular Law we have
$P'S\cap\N_H(Q)=(P'\cap\N_H(Q))S=S$.
It follows that $P'S$ is a Sylow $p$-subgroup of $H$, and $P'S=P^x$ for some $x\in H$.
Replacing $Q$ by $Q^{x^{-1}}$ and $S$ by $S^{x^{-1}}$ (which changes nothing above,
since $P'\trianglelefteq H$), we may assume $P=P'S$ with $S\le\N_H(Q)$.

\medskip\noindent\textbf{Step 5: $P$ normalizes $Q$.}
Of course, since $P$ is a $p$-subgroup, $P'\le\Phi(P)$. Therefore
\[
P=P'S=\Phi(P)\,S .
\]
Elements of $\Phi(P)$ are non-generators, so $P=S$. Hence $P\le\N_H(Q)$.

\medskip\noindent\textbf{Conclusion.}
$PQ$ is a subgroup of $H$ of order $|P|\,|Q|=|H|$, so $H=PQ$. Both $P$ and $Q$
normalize $Q$, so $Q\trianglelefteq H$. Thus $Q$ is a normal $p$-complement of
$H=\N_G(P')$. \hfill$\square$

\section*{Proof of (ii) $\Rightarrow$ (i)}

Assume (ii), that is, $H$ has a normal $p$-complement $K$ and $\C_G(P)$ is a $p$-group.
Then $H=PK$ with $P\cap K=1$. Since $P\le\N_H(P)$, Dedekind's Modular Law gives
\[
\N_G(P)=\N_H(P)=\N_H(P)\cap PK=P\,\bigl(\N_H(P)\cap K\bigr)=P\,\N_K(P).
\]
Now $N_K(P)$ normalizes $P$, and $P$ normalizes $\N_K(P)$ because
$K\trianglelefteq H$. Hence
\[
[P,\N_K(P)]\le P\cap K=1,
\]
so $\N_K(P)=\C_K(P)\le \C_G(P)$. Thus $\N_K(P)$ is both a $p'$-group (as a subgroup
of $K$) and a $p$-group (as a subgroup of $\C_G(P)$), so $\N_K(P)=1$. Therefore
$\N_G(P)=P$; in particular $\N_G(P)$ is a $p$-group, which is (i). \hfill$\square$

\section*{Remark}
The argument for (ii) $\Rightarrow$ (i) shows more generally that if $\N_G(P')$ has a
normal $p$-complement $K$, then
\[
\N_G(P)=P\times \C_K(P).
\]
So the hypothesis on $\C_G(P)$ cannot be dropped: it is exactly what rules out
$p'$-elements centralizing $P$. For example, let $G$ be a nilpotent group, $P\in\mathrm{Syl}_p(G)$, but $G$ not being a $p$-group. Then $\N_G(P')=G$ has a normal
$p$-complement, but $\N_G(P)=G>P$.

TIAS School for Business and Society, Utrecht, The Netherlands
\newline
\newline
E-mail: n.s.hekster@tias.edu
\end{document}